\documentclass{amsart}
\usepackage{amsfonts,graphicx,rotating}
\usepackage{amssymb}
\usepackage[hidelinks]{hyperref}
\usepackage{tikz-cd}
\usepackage{ctable}
\usepackage{pgfplots}
\pgfplotsset{compat=1.18} 

\makeatletter
\@namedef{subjclassname@2020}{\textup{2020} AMS Subject Classification}
\makeatother

\newtheorem{theorem}{Theorem}[section]
\newtheorem{lemma}[theorem]{Lemma}

\newtheorem{proposition}[theorem]{Proposition}

\theoremstyle{definition}

\theoremstyle{remark}
\newtheorem{remark}[theorem]{Remark}

\numberwithin{equation}{section}


\begin{document}

\title[On the number of chain components of the hyperspace $\mathcal K(X)$]{On the number of chain components of the induced dynamical system on the hyperspace $\mathcal K(X)$}

\author{Petar Stoj\v ci\' c}
\address{Mathematical Institute SASA, 
Knez Mihailova 36, 
 Belgrade, 
 Serbia}
\email{pstojcic@mi.sanu.ac.rs}

\thanks{}






\begin{abstract}
  We study the relationship between the number $m$ of chain components of a dynamical system and the number of chain components of the induced dynamical system on the hyperspace of nonempty compact subsets. We prove that $m+\binom{m}{2}$ is a lower bound for the latter number, and that there is no upper bound. Moreover, we establish that, in general, $m+\binom{m}{2}$ is the sharpest lower bound by constructing an example in which the induced dynamical system has exactly $m+\binom{m}{2}$ chain components.
\end{abstract}

\maketitle



\section{Introduction}
\label{intro}

From a dynamical system on a compact metric space one can obtain induced dynamical systems on hyperspaces, which amounts to applying various functors from the category of compact metric spaces and continuous maps to itself. The most common one is the functor $\mathcal K$ that assigns to such a space $X$ the space of its nonempty compact subsets $\mathcal K(X)$ equipped with the Hausdorff metric. Other examples include a sequence of functors $\mathcal F_n$, $n\in\mathbb N$, where $\mathcal F_n(X)$ is the subspace of $\mathcal K(X)$ consisting of the sets of cardinality at most $n$ ($\mathcal F_n(X)$ is the so-called \em $n$-th symmetric product \em of $X$), as well as the functor $\mathcal F$, in which the hyperspace $\mathcal F(X)$ consists of all finite nonempty subsets of $X$.

In recent decades, relations between the dynamics of a given dynamical system and the dynamics of induced systems on hyperspaces have been studied in many papers. Although not comprehensive, notable examples include: Rom\'an-Flores \cite{RF}, Banks \cite{B}, Acosta, Illanes and M\'endez-Lango \cite{AIM}, Sharma and Nagar \cite{SN}, Fern\'andez, Good, Puljiz and Ram\'irez \cite{FGPR}, Akin, Auslander and Nagar \cite{AAN}.

 The concepts of chain recurrence as a weak, more general type of recurrence and of the associated chain recurrent set were first introduced by Charles Conley in the 1970s, most notably in his monograph \cite{C}, in the setting of flows on compact metric spaces. These concepts are the foundation of Conley's Decomposition Theorem, also known as The Fundamental Theorem of Dynamical Systems, which, in the case of discrete dynamical systems, states that the iteration of a homeomorphism of a compact metric space decomposes the space into a chain recurrent part and a gradient-like part. In particular, there exists a complete Lyapunov function which is constant on each chain component of the chain recurrent set and strictly decreases under iteration of the map on the gradient-like part.   

In \cite{ARFDS}, the authors studied the chain recurrent set of the induced system on $\mathcal K(X)$ in terms of the chain recurrent set of the dynamical system on $X$ which induced it. In particular, they tried to establish a relation between the numbers of chain components of these systems. However, there were some oversights in their arguments.

Motivated by some of the ideas and insights from \cite{ARFDS}, in this paper we are concerned with the following question: If $m<+\infty$ is the number of chain components in a dynamical system on a compact metric space $X$, what can we say about the number of chain components in the induced dynamical system on $\mathcal K(X)$? Our main result is stated in the following two theorems, and it establishes that $m+\binom{m}{2}$ is the sharpest lower bound for the number of chain components in $\mathcal K(X)$. We also provide examples which show that, in general, there is no upper bound for this number in terms of $m$.

\begin{theorem}\label{glavna teorema - intro}
    Suppose that a dynamical system on a compact metric space $X$ has exactly $m$ chain components. Then the induced dynamical system on $\mathcal K(X)$ has at least $m+\binom{m}{2}$ chain components.
\end{theorem}

\begin{theorem}\label{m - intro}
    Let $m$ be a positive integer, $[0,m-1]$ the closed interval on the real line (with the Euclidean metric), and $f:[0,m-1]\rightarrow[0,m-1]$ the dynamical system given with 
    \[f(x)=k+(x-k)^2\, \mbox{ for } \, x\in[k,k+1], \quad 0\le k\le m-2.\]
    Then this dynamical system has exactly $m$ chain components, while
    the induced dynamical system on $\mathcal K([0,m-1])$ has exactly $m+\binom{m}{2}$ chain components.
\end{theorem}

In the following section we introduce definitions and facts used later in the paper. Section \ref{genres} contains the proof of Theorem \ref{glavna teorema - intro} and some general facts concerning chain recurrent points in $X$ and $\mathcal K(X)$. In Section \ref{examples} we prove Theorem \ref{m - intro} and establish nonexistence of an upper bound for the number of chain components in the induced dynamical system.

\section{Preliminaries}

A (topological discrete) \em dynamical system \em consists of a compact metric space $(X,d)$ and a continuous map $f:X\rightarrow X$. If $f$ is a homeomorphism, we say that the dynamical system is \em reversible\em.

Let $\varepsilon>0$. An \em $\varepsilon$-chain \em in the dynamical system $f:X\rightarrow X$ is a tuple $(x_0,x_1,\ldots,x_r)$ of points in $X$ such that $d(f(x_i),x_{i+1})<\varepsilon$ for all $i\in\{0,1,\ldots,r-1\}$. In that situation we say that $(x_0,x_1,\ldots,x_r)$ is an $\varepsilon$-chain from $x_0$ to $x_r$, or that it connects $x_0$ with $x_r$. The integer $r\ge1$ is called the \em length \em of the $\varepsilon$-chain $(x_0,x_1,\ldots,x_r)$.

A point $x\in X$ is said to be \em chain recurrent \em if for every $\varepsilon>0$ there exists an $\varepsilon$-chain connecting $x$ with itself. It is obvious that if $x$ is a fixed point of $f$, then $x$ is chain recurrent (namely, $(x,x)$ is an $\varepsilon$-chain for any $\varepsilon>0$). More generally, every periodic point (i.e., a point $x\in X$ such that $f^r(x)=x$ for some $r\in\mathbb N$) is chain recurrent---for any $\varepsilon>0$, $(x,f(x),f^2(x),\ldots,f^{r-1}(x),x)$ is an $\varepsilon$-chain. The set of all chain recurrent points in the dynamical system $f:X\rightarrow X$ is called the \em chain recurrent set \em of the dynamical system, and it is denoted by $\mathcal C(f)$. A basic fact in the theory of dynamical systems is that $\mathcal C(f)$ is a closed subset of $X$. 

We are interested in the well-known equivalence relation on the set $\mathcal C(f)$. For two points $x,y\in\mathcal C(f)$ we write $x\sim y$ if for every $\varepsilon>0$ there is an $\varepsilon$-chain from $x$ to $y$ and an $\varepsilon$-chain from $y$ to $x$. The equivalence classes of this relation are called the \em chain components \em of the dynamical system $f:X\rightarrow X$ (or simply, of $X$).

\medskip

The \em hyperspace \em $\mathcal K(X)$ consists of nonempty compact subsets of $X$, and it is endowed with the \em Hausdorff metric\em: for $A,B\in \mathcal K(X)$,
\[H(A,B)=\max\Big\{\max_{a\in A}d(a,B),\max_{b\in B}d(b,A)\Big\},\]
where $d(a,B)=\displaystyle\min_{b\in B}d(a,b)$ and $d(b,A)=\displaystyle\min_{a\in A}d(b,a)$. Note that for $\varepsilon>0$ one has the following equivalence:
\[H(A,B)<\varepsilon \quad \Longleftrightarrow \quad d(a,B)<\varepsilon \mbox{ for all } a\in A \,\, \mbox{ and }\,\, d(b,A)<\varepsilon \mbox{ for all } b\in B.\]
Moreover, if $A\subseteq B$, then $H(A,B)<\varepsilon$ comes down to $d(b,A)<\varepsilon$ for all $b\in B\setminus A$.

It is well known that the metric space $(\mathcal K(X),H)$ is also compact.
The induced (continuous) map $\widetilde f:\mathcal K(X)\rightarrow\mathcal K(X)$ is defined by $\widetilde f(A):=f(A)$. This constitutes the \em induced dynamical system \em $\widetilde f:\mathcal K(X)\rightarrow\mathcal K(X)$ on the hyperspace $\mathcal K(X)$.

In what follows we investigate the relationship between the chain recurrent sets $\mathcal C(f)\subseteq X$ and $\mathcal C(\widetilde f)\subseteq\mathcal K(X)$, and in particular, the numbers of chain components of these two dynamical systems.

\section{General results}\label{genres}

In this section $f:X\rightarrow X$ is an arbitrary dynamical system on an arbitrary compact metric space $X$ and $\widetilde f:\mathcal K(X)\rightarrow\mathcal K(X)$ is the induced dynamical system on the hyperspace $\mathcal K(X)$. The aim is to prove Theorem \ref{glavna teorema - intro}. Along the way, we will establish some useful facts concerning chain recurrent points in $X$ and $\mathcal K(X)$. We begin by presenting a way of constructing chains in $X$ from a given chain in the hyperspace $\mathcal K(X)$.

\begin{lemma}\label{lanac u hiperprostoru --> lanac u prostoru}
For $\varepsilon>0$ let $(A_0,A_1,\ldots,A_r)$ be an $\varepsilon$-chain in the hyperspace $\mathcal K(X)$.
\begin{itemize}
    \item[(a)] For every $x\in A_0$ there exists $y\in A_r$ (which depends on $x$ and $\varepsilon$) and an $\varepsilon$-chain $(x,a_1,\ldots,a_{r-1},y)$ in the space $X$, where $a_i\in A_i$ for $i=1,\ldots,r-1$.
    \item[(b)] For every $y\in A_r$ there exists $x\in A_0$ (which depends on $y$ and $\varepsilon$) and an $\varepsilon$-chain $(x,a_1,\ldots,a_{r-1},y)$ in the space $X$, where $a_i\in A_i$ for $i=1,\ldots,r-1$.
\end{itemize}
\end{lemma}
\begin{proof}
    Let $x\in A_0$ and $1\le k\le r$. Suppose that we have constructed an $\varepsilon$-chain $(a_0,a_1,\ldots,a_{k-1})$, where $a_0=x$ and $a_i\in A_i$ for all $i=0,1,\ldots,k-1$. Since $H\big(f(A_{k-1}),A_k\big)<\varepsilon$ and $f(a_{k-1})\in f(A_{k-1})$ there exists $a_k\in A_k$ with the property $d(f(a_{k-1}),a_k)<\varepsilon$. So we can extend the $\varepsilon$-chain $(a_0,a_1,\ldots,a_{k-1})$ by adding $a_k$ at the end. Now $y:=a_r$ is a point with the desired property. This proves (a).

    For (b), fix $y\in A_r$ and $1\le k\le r$. Let $a_r=y$ and assume that we have an $\varepsilon$-chain $(a_k,\ldots,a_{r-1},a_r)$ with $a_i\in A_i$ for $k\le i\le r$. So $a_k\in A_k$ and using the fact $H\big(f(A_{k-1}),A_k\big)<\varepsilon$ we obtain $a_{k-1}\in A_{k-1}$ such that $d(f(a_{k-1}),a_k)<\varepsilon$. Therefore $(a_k,\ldots,a_{r-1},a_r)$ can be extended to the left by adding $a_{k-1}$. Taking $x:=a_0$ finishes the proof.
\end{proof}

We will use this lemma to relate chain recurrent points in $X$ to those in $\mathcal K(X)$.

\begin{proposition}\label{neophodan uslov}
    Let $A$ be a chain recurrent point in the hyperspace $\mathcal K(X)$. Then $A$ contains a chain recurrent point in $X$.
\end{proposition}
\begin{proof}
We will construct a sequence $(a_n)_{n\in\mathbb N}$ of elements of $A$ with the property that for every $n\in\mathbb N$ there exists a $(1/n)$-chain connecting $a_n$ with itself.  

\medskip

For a fixed $n\in\mathbb N$ let $(A,K_1,\ldots,K_r,A)$ be a $(1/2n)$-chain in the hyperspace (here we use the fact that $A$ is chain recurrent). Now choose a finite $(1/2n)$-net $N_{1/2n}\subseteq A$ of the compact set $A$. Then $H(A,N_{1/2n})<1/2n$, and therefore 
\[H\big(f(K_r),N_{1/2n}\big)\le H\big(f(K_r),A\big)+H(A,N_{1/2n})<\frac{1}{2n}+\frac{1}{2n}=\frac{1}{n},\]
which means that $(A,K_1,\ldots,K_r,N_{1/2n})$ is a $(1/n)$-chain. Now choose a point $y_1\in N_{1/2n}\subseteq A$. By Lemma \ref{lanac u hiperprostoru --> lanac u prostoru}(a) there is a point $y_2\in N_{1/2n}$ and a $(1/n)$-chain in $X$ connecting $y_1$ to $y_2$. Now do the same for the point $y_2\in N_{1/2n}\subseteq A$ and obtain a $(1/n)$-chain from $y_2$ to a point $y_3\in N_{1/2n}$, and so on. Since the set $N_{1/2n}$ is finite, there must be a point $a_n\in N_{1/2n}\subseteq A$ which repeats in the sequence $y_1,y_2,y_3,\ldots$, and hence by concatenating the appropriate $(1/n)$-chains we get a $(1/n)$-chain connecting $a_n$ with itself.

\medskip 

The constructed sequence $(a_n)_{n\in\mathbb N}\subseteq A$ has a convergent subsequence by the compactness of $A$. Let $a\in A$ be the limit point of the subsequence, and let us prove that $a$ is a chain recurrent point in $X$. 

Fix $\varepsilon>0$. We want to construct an $\varepsilon$-chain from $a$ to itself. Since $f$ is continuous at $a$ there exists $\delta$ such that $0<\delta<\varepsilon/2$ and such that for all $x\in X$ the following implication holds
\begin{equation}\label{neprekidnost}
d(x,a)<\delta \quad \Longrightarrow \quad d(f(x),f(a))<\frac{\varepsilon}{2}.
\end{equation}
Now take $a_n$ from the subsequence such that $d(a_n,a)<\delta$ and $1/n<\varepsilon/2$. By the construction of the sequence there is a $(1/n)$-chain $(a_n,x_1,\ldots,x_s,a_n)$ in $X$, and let us show that $(a,x_1,\ldots,x_s,a)$ is an $\varepsilon$-chain. By (\ref{neprekidnost}) we have
\[d(f(a),x_1)\le d(f(a),f(a_n))+d(f(a_n),x_1)<\frac{\varepsilon}{2}+\frac{1}{n}<\varepsilon,\]
since $d(a_n,a)<\delta$ and $1/n<\varepsilon/2$. For $1\le i\le s-1$ it holds $d(f(x_i),x_{i+1})<1/n<\varepsilon$, and finally
\[d(f(x_s),a)\le d(f(x_s),a_n)+d(a_n,a)<\frac{1}{n}+\delta<\varepsilon,\]
since both $1/n$ and $\delta$ are less than $\varepsilon/2$. This concludes the proof.
\end{proof}

Proposition \ref{neophodan uslov} states that a necessary condition for a compact set $A\in\mathcal K(X)$ to belong to $\mathcal C(\widetilde f)$ is that it intersects $\mathcal C(f)$. We now state and prove that a sufficient condition for $A\in\mathcal C(\widetilde f)$ is that $A$ is contained in the chain recurrent set $\mathcal C(f)$.

\begin{proposition}\label{dovoljan uslov}
    Let $A\in\mathcal K(X)$. If $A\subseteq\mathcal C(f)$, then $A\in\mathcal C(\widetilde f)$.
\end{proposition}
\begin{proof}
    Let $\varepsilon>0$ be arbitrary. We need to construct an $\varepsilon$-chain $(A,B_1,\ldots,B_{r-1},A)$ in the hyperspace $\mathcal K(X)$. Due to continuity of $\widetilde f:\mathcal K(X)\rightarrow\mathcal K(X)$ at $A$, there exists $\delta$ such that $0<\delta<\varepsilon/2$ and that for all $K\in\mathcal K(X)$ one has the implication
    \[
H(K,A)<\delta \quad \Longrightarrow \quad H\big(f(K),f(A)\big)<\frac{\varepsilon}{2}.
\]
Now choose a finite $\delta$-net $N_\delta\subseteq A$ of the compact set $A$. Then $H(N_\delta,A)<\delta<\varepsilon/2$, and so $H\big(f(N_\delta),f(A)\big)<\varepsilon/2$. Hence, it will be enough to construct an $(\varepsilon/2)$-chain $(N_\delta,B_1,\ldots,B_{r-1},N_\delta)$. Namely, then we will have that $(A,B_1,\ldots,B_{r-1},A)$ is an $\varepsilon$-chain, because 
\[H\big(f(A),B_1\big)\le H\big(f(A),f(N_\delta)\big)+H\big(f(N_\delta),B_1\big)<\frac{\varepsilon}{2}+\frac{\varepsilon}{2}=\varepsilon,\]
and
\[H\big(f(B_{r-1}),A\big)\le H\big(f(B_{r-1}),N_\delta\big)+H\big(N_\delta,A\big)<\frac{\varepsilon}{2}+\frac{\varepsilon}{2}=\varepsilon.\]

Let us denote by $s$ the cardinality of $N_\delta$, and let $N_\delta=\{a_1,a_2,\ldots,a_s\}$. Since $N_\delta\subseteq A\subseteq\mathcal C(f)$, for $1\le i\le s$ the point $a_i$ is chain recurrent, so we can choose an $(\varepsilon/2)$-chain in $X$ of the form $(a_i,x_{i,1},x_{i,2},\ldots,x_{i,r_i-1},a_i)$, whose length is $r_i$. If $r$ is the least common multiple of the numbers $r_1,r_2,\ldots,r_s$, for each $i$ we can concatenate the chain $(a_i,x_{i,1},x_{i,2},\ldots,x_{i,r_i-1},a_i)$ to itself several times to obtain an $(\varepsilon/2)$-chain $(a_i,b_{i,1},b_{i,2},\ldots,b_{i,r-1},a_i)$ of length $r$.

Now for $1\le j\le r-1$ we define $B_j:=\{b_{1,j},b_{2,j},\ldots,b_{s,j}\}\in\mathcal K(X)$. We claim that $(N_\delta,B_1,\ldots,B_{r-1},N_\delta)$ is an $(\varepsilon/2)$-chain. If we additionally define $b_{i,0}=b_{i,r}:=a_i$, $1\le i\le s$, and $B_0=B_r:=\{a_1,a_2,\ldots,a_s\}=N_\delta$, then we are left to prove that for $0\le j\le r-1$ one has $H\big(f(B_j),B_{j+1}\big)<\varepsilon/2$. However, this is straightforward from $d\big(f(b_{i,j}),b_{i,j+1}\big)<\varepsilon/2$ for all $i$ such that $1\le i\le s$ (which is true because $(b_{i,0},b_{i,1},b_{i,2},\ldots,b_{i,r-1},b_{i,r})$ is an $(\varepsilon/2)$-chain).
\end{proof}

\begin{remark}
    Another way to state this proposition is $\mathcal K(\mathcal C(f))\subseteq\mathcal C(\widetilde f)$, which was shown by other methods within \cite[Theorem 3.1]{ARFDS}.
The opposite inclusion $\mathcal C(\widetilde f)\subseteq\mathcal K(\mathcal C(f))$ does not hold in general. For example, if the dynamical system $f:X\rightarrow X$ is reversible (i.e., if $f$ is a homeomorphism), then $X$ itself is a fixed point, and therefore, a chain recurrent point in the induced dynamical system $\widetilde f:\mathcal K(X)\rightarrow\mathcal K(X)$. However, $\mathcal C(f)$ may be a proper subset of $X$ (see e.g.\ Proposition \ref{0 i 1}).
\end{remark}

We are now able to prove Theorem \ref{glavna teorema - intro}, which we now restate for convenience.

\begin{theorem}\label{glavna teorema}
    Suppose that the space $X$ has exactly $m$ chain components. Then the hyperspace $\mathcal K(X)$ has at least $m+\binom{m}{2}$ chain components.
\end{theorem}
\begin{proof}
    We start by choosing $m$ points $x_1,x_2,\ldots,x_m\in\mathcal C(f)$, one from each of the chain components of $X$. First of all, every subset of $\{x_1,x_2,\ldots,x_m\}$ is a chain recurrent point in $\mathcal K(X)$ by Proposition \ref{dovoljan uslov}. We are going to prove that subsets of cardinality $1$ and $2$ all belong to different chain components in $\mathcal K(X)$. The number of these subsets is $m+\binom{m}{2}$, and so the theorem will follow. 

    \medskip 

    For two distinct points $a,b\in\{x_1,x_2,\ldots,x_m\}$ let us show that compact sets $\{a\}$ and $\{b\}$ are not in the same component in $\mathcal K(X)$. Suppose to the contrary that for all $\varepsilon>0$ there are $\varepsilon$-chains in the hyperspace connecting $\{a\}$ and $\{b\}$ in both directions. But then Lemma \ref{lanac u hiperprostoru --> lanac u prostoru}(a) gives us $\varepsilon$-chains in the space $X$ both from $a$ to $b$ and from $b$ to $a$. This contradicts the fact that $a$ and $b$ are from different components in $X$. 

    \medskip

    We now take a two-element subset $\{a,b\}$ and a one-element subset $\{c\}$ of the set $\{x_1,x_2,\ldots,x_m\}$. So $a\neq b$ and suppose also that $a\neq c$ (we allow the possibility $b=c$). Assume that $\{a,b\}\sim\{c\}$ in $\mathcal C(\widetilde f)$. We will derive a contradiction by showing that then $a\sim c$ in $\mathcal C(f)$. Let $\varepsilon>0$ be arbitrary. By the assumption there are $\varepsilon$-chains in $\mathcal K(X)$ from $\{a,b\}$ to $\{c\}$ and from $\{c\}$ to $\{a,b\}$. From the first one, using Lemma \ref{lanac u hiperprostoru --> lanac u prostoru}(a), we obtain an $\varepsilon$-chain in $X$ from $a$ to $c$, and from the second, using Lemma \ref{lanac u hiperprostoru --> lanac u prostoru}(b), we get an $\varepsilon$-chain from $c$ to $a$.

    \medskip

    Finally, take two distinct two-element subsets $\{a,b\}$ and $\{c,e\}$ of $\{x_1,\ldots,x_m\}$, and suppose that e.g.\ $a\notin\{c,e\}$. We want to prove that $\{a,b\}$ and $\{c,e\}$ are not in the same chain component of the hyperspace. As before, assume to the contrary that they are.

    In the rest of the proof, for $x,y\in\mathcal C(f)$ and $\varepsilon>0$, $x\stackrel{\varepsilon}\longrightarrow y$ will mean that there exists an $\varepsilon$-chain from $x$ to $y$. So $x\sim y$ amounts to 
    \[x\stackrel{\varepsilon}\longrightarrow y\stackrel{\varepsilon}\longrightarrow x \, \mbox{ for all } \varepsilon>0.\] 
    Furthermore, it is obvious that this is equivalent to 
    \[x\stackrel{1/n}\longrightarrow y\stackrel{1/n}\longrightarrow x \, \mbox{ for infinitely many positive integers } n.\]
    
    We will prove that for all positive integers $n$ either 
    \begin{equation}\label{c}
     a\stackrel{1/n}\longrightarrow c\stackrel{1/n}\longrightarrow a   
    \end{equation} or 
    \begin{equation}\label{e}
     a\stackrel{1/n}\longrightarrow e\stackrel{1/n}\longrightarrow a,   
    \end{equation} 
    thereby establishing that either \eqref{c} holds for infinitely many integers, i.e., $a\sim c$, or \eqref{e} holds for infinitely many integers, i.e., $a\sim e$, which leads to a contradiction, because $a$ is not in the same component with neither $c$ nor $e$. 
    
   So in order to finish the proof, we fix a positive integer $n$ and prove that $a\stackrel{1/n}\longrightarrow y\stackrel{1/n}\longrightarrow a$ for some $y\in\{c,e\}$. Using the assumption that $\{a,b\}$ and $\{c,e\}$ are in the same chain component, we choose a $(1/n)$-chain from $\{a,b\}$ to $\{c,e\}$ and a $(1/n)$-chain from $\{c,e\}$ to $\{a,b\}$. From Lemma \ref{lanac u hiperprostoru --> lanac u prostoru}(a) we conclude that either $a\stackrel{1/n}\longrightarrow c$ or $a\stackrel{1/n}\longrightarrow e$. Suppose w.l.o.g.\ that $a\stackrel{1/n}\longrightarrow c$.
   
   If $a\stackrel{1/n}\longrightarrow e$ as well, then we have $a\stackrel{1/n}\longrightarrow y\stackrel{1/n}\longrightarrow a$ for some $y\in\{c,e\}$, because by Lemma \ref{lanac u hiperprostoru --> lanac u prostoru}(b) one of the relations $c\stackrel{1/n}\longrightarrow a$ and $e\stackrel{1/n}\longrightarrow a$ must hold.

   If the relation $a\stackrel{1/n}\longrightarrow e$ does not hold, then Lemma \ref{lanac u hiperprostoru --> lanac u prostoru}(b) ensures that $b\stackrel{1/n}\longrightarrow e$. We now show that $c\stackrel{1/n}\longrightarrow a$, which will complete the proof. If this were not the case, then by Lemma \ref{lanac u hiperprostoru --> lanac u prostoru}(a) we would have $c\stackrel{1/n}\longrightarrow b$, and by part (b) of the same lemma $e\stackrel{1/n}\longrightarrow a$ would hold. However, then we would have $c\stackrel{1/n}\longrightarrow b\stackrel{1/n}\longrightarrow e\stackrel{1/n}\longrightarrow a$, a contradiction. Therefore $c\stackrel{1/n}\longrightarrow a$, and we are done.
\end{proof}

\section{Examples}\label{examples}

Theorem \ref{glavna teorema - intro} states that if a dynamical system on a compact metric space $X$ has $m$ chain components, then $m+\binom{m}{2}$ is a lower bound for the number of chain components in the induced dynamical system on the hyperspace $\mathcal K(X)$. In what follows we show that, in general, this is the sharpest lower bound. We do that by providing (for an arbitrary $m\ge2$) an example of a dynamical system with $m$ chain components whose induced dynamical system has exactly $m+\binom{m}{2}$ chain components (see Theorem \ref{m} below, in which the content of Theorem \ref{m - intro} is restated in more detail).

We also prove that in general there is no upper bound for the number of chain components of the induced dynamical system (in terms of $m$). Moreover, it turns out that for any number $N$ one can construct a dynamical system $f:X\rightarrow X$ with only one chain component such that the number of chain components of the induced system $\widetilde f:\mathcal K(X)\rightarrow\mathcal K(X)$ is greater than $N$.

\subsection{The case $m=2$}

Let us now construct an example of a dynamical system with $m=2$ chain components such that the induced system has exactly $m+\binom{m}{2}=3$ chain components. We consider the compact space $X=[0,1]$ (with Euclidean metric) and the homeomorphism $f:[0,1]\rightarrow[0,1]$ given with $f(x)=x^2$. Let us show first that $\mathcal C(f)=\{0,1\}$, and moreover, that $0$ and $1$ are not in the same chain component.

\begin{proposition}\label{0 i 1}
    The points $0$ and $1$ are the only chain recurrent points in the dynamical system $f:[0,1]\rightarrow[0,1]$, $f(x)=x^2$. These two points are not in the same chain component, i.e., the chain components are $\{0\}$ and $\{1\}$.
\end{proposition}
\begin{proof}
    The fixed points in this dynamical system are $0$ and $1$, hence these points are chain recurrent. Let $x\in(0,1)$ and $\varepsilon=(x-x^2)/2$. Note that $\varepsilon>0$ since $x^2<x$. We are going to prove that there is no $\varepsilon$-chain connecting $x$ with itself, which will mean that the points in the interior of $[0,1]$ are not chain recurrent. More precisely, we establish by induction on $r$ that if $(x,x_1,\ldots,x_r)$ is an $\varepsilon$-chain, then $x_r<x$. 

    Since $x_1-x^2\le|x_1-x^2|=d(f(x),x_1)<\varepsilon=(x-x^2)/2$, we have $x_1<(x+x^2)/2<x$ (because $x^2<x$), which is the induction base. 
    
    Suppose now that $r\ge2$ and that $x_{r-1}<x$. Then $x_{r-1}^2<x^2$, and similarly we obtain $x_r-x^2<x_r-x_{r-1}^2\le|x_r-x_{r-1}^2|=d(f(x_{r-1}),x_r)<\varepsilon=(x-x^2)/2$, which leads to $x_r<x$. This completes the induction step.

    It remains to prove that $0$ and $1$ are not in the same chain component. This will follow from the fact that there is no $(1/8)$-chain from $0$ to $1$. Namely, if $(0,x_1,\ldots,x_r)$ is a $(1/8)$-chain, then by induction on $r$ (similarly as in the first part of the proof) we conclude that $x_r<1/2$ (since for $x=1/2$, $(x-x^2)/2=1/8$).
\end{proof}

From Proposition \ref{dovoljan uslov} we know that $\{0\}$, $\{1\}$ and $\{0,1\}$ are chain recurrent points in the hyperspace, while from Theorem \ref{glavna teorema} and its proof we conclude that they belong to three different chain components in $\mathcal K([0,1])$. Now we want to establish that any other chain recurrent point $A\in\mathcal K([0,1])$ belongs to one of these three components.

For that purpose let us note that for $A,B\in\mathcal K([0,1])$ one has
\begin{equation}\label{minmax}
d(\min A,\min B)\le H(A,B) \, \mbox{ and } \, d(\max A,\max B)\le H(A,B).
\end{equation}
Namely, if e.g.\ $\min A\le\min B$, then $\min B$ is the point in $B$ which is closest to $\min A$, and so
\[d(\min A,\min B)=\min_{b\in B}d(\min A,b)=d(\min A,B).\]
Therefore, $d(\min A,\min B)\le\max_{a\in A}d(a,B)\le H(A,B)$. Similar argument works for the second inequality in \eqref{minmax} (involving maximums).

Note also that for any $A\in\mathcal K([0,1])$ one has $\min f(A)=f(\min A)$ and $\max f(A)=f(\max A)$ (because $f$ is an increasing function). Combining this with \eqref{minmax} we obtain that if $(A_0,A_1,\ldots,A_r)$ is an $\varepsilon$-chain in the hyperspace $\mathcal K([0,1])$, then 
\[(\min A_0,\min A_1,\ldots,\min A_r) \, \mbox{ and } \, (\max A_0,\max A_1,\ldots,\max A_r)\] 
are $\varepsilon$-chains in the space $[0,1]$. Therefore, if $A\in\mathcal K([0,1])$ is chain recurrent, then so are $\min A$ and $\max A$. The next lemma now follows from Proposition \ref{0 i 1}.

\begin{lemma}\label{min,max,0,1}
    If $A$ is a chain recurrent point in the hyperspace $\mathcal K([0,1])$, then $\min A,\max A\in\{0,1\}$.
\end{lemma}

\begin{remark}
  For example, $[1/2,1]\in\mathcal K([0,1])$ is not chain recurrent, although this compact set intersects $\mathcal C(f)=\{0,1\}$. This shows that the necessary condition for $A\in\mathcal C(\widetilde f)$ established in Proposition \ref{neophodan uslov} (i.e., the condition $A\cap\mathcal C(f)\neq\emptyset$) is not sufficient.  
\end{remark}

It remains to show that for a chain recurrent point $A\in\mathcal K([0,1])$ one has $A\sim\{\min A,\max A\}$. This is obvious if $\min A=\max A$, since then $A=\{\min A,\max A\}$. So assume $\min A=0$, $\max A=1$, and let us prove that for any $\varepsilon>0$ there exists an $\varepsilon$-chain from $A$ to $\{0,1\}$ and an $\varepsilon$-chain from $\{0,1\}$ to $A$.

\medskip

For an arbitrary $\varepsilon>0$, let $x\in[0,1]$ be such that $1-\varepsilon<x<1$. Then the sequence $x^{2^n}$ tends to zero, so we can choose a positive integer $r$ with the property $x^{2^r}<\varepsilon$. 

\medskip

We are going to show that $(A,A_0,A_1,\ldots,A_{r-1},\{0,1\})$ is an $\varepsilon$-chain in $\mathcal K([0,1])$, where 
\[A_n=\big([0,x^{2^n}]\cap f^{n+1}(A)\big)\cup\{1\},\quad n\ge0.\]
Note that $f(A_n)=A_{n+1}$ (since $f$ is a bijection, $f([0,x^{2^n}])=[0,x^{2^{n+1}}]$ and $f(1)=1$). Therefore, we are left to check the inequalities 
\begin{equation}\label{nejednakosti1}
H(f(A),A_0)<\varepsilon \quad \mbox{ and } \quad H(A_r,\{0,1\})<\varepsilon.
\end{equation}
Note that $0=\min A\in A$ and $1=\max A\in A$ imply $0,1\in f^n(A)$ for all integers $n$ (since $0$ and $1$ are fixed points of $f$), and therefore $0,1\in A_n$ for all $n\ge0$.

For the first inequality in \eqref{nejednakosti1}, we have $A_0=\big([0,x]\cap f(A)\big)\cup\{1\}\subseteq f(A)$, and if a point $y\in f(A)$ does not belong to $A_0$, then $1-\varepsilon<x<y<1$, and so $d(y,A_0)\le d(y,1)<\varepsilon$. 

For the second inequality in \eqref{nejednakosti1}, $\{0,1\}\subseteq A_r$, and for a point $z\in A_r\setminus\{0,1\}$ we have $z\in[0,x^{2^r}]$, so $0<z\le x^{2^r}<\varepsilon$, which means that $d(z,\{0,1\})\le d(z,0)<\varepsilon$.

\medskip

We now prove that $(\{0,1\},B_0,B_1,\ldots,B_{r-1},A)$ is an $\varepsilon$-chain, where
\[B_n=\{0\}\cup\big([x^{2^n},1]\cap f^{n-r}(A)\big),\quad n\ge0.\]
Again, $f(B_n)=B_{n+1}$, so since $f(\{0,1\})=\{0,1\}$ we need to verify the inequalities 
\begin{equation}\label{nejednakosti2}
H(\{0,1\},B_0)<\varepsilon \quad \mbox{ and } \quad H(B_r,A)<\varepsilon.
\end{equation}

We have $\{0,1\}\subseteq B_0$, and for $y\in B_0=\{0\}\cup\big([x,1]\cap f^{-r}(A)\big)$, if $y\notin\{0,1\}$, then $1-\varepsilon<x\le y<1$, and so $d(y,\{0,1\})\le d(y,1)<\varepsilon$. The first inequality from \eqref{nejednakosti2} follows.

Finally, to prove the second one we note that $B_r=\{0\}\cup\big([x^{2^r},1]\cap A\big)\subset A$. On the other hand, if $a\in A\setminus B_r$, then $0<a<x^{2^r}<\varepsilon$, and we conclude $d(a,B_r)\le d(a,0)<\varepsilon$. This verifies that $H(A,B_r)<\varepsilon$.

\medskip

Thus we have proved the following theorem.

\begin{theorem}\label{m=2}
    The induced dynamical system $\widetilde f:\mathcal K([0,1])\rightarrow \mathcal K([0,1])$ (where $f:[0,1]\rightarrow[0,1]$ is given with $f(x)=x^2$) has exactly three chain components, whose representatives are $\{0\}$, $\{1\}$ and $\{0,1\}$. The component of $A\in\mathcal C(\widetilde f)$ is the one whose representative is $\{\min A,\max A\}$ (see Lemma \ref{min,max,0,1}).
\end{theorem}

\subsection{The case of arbitrary $m\ge2$}

We now generalize the example from the previous subsection (which considered the case $m=2$) and construct a dynamical system $f:X\rightarrow X$ with $m$ chain components such that the induced system $\widetilde f:\mathcal K(X)\rightarrow\mathcal K(X)$ has exactly $m+\binom{m}{2}$ chain components. Loosely speaking, we are going to take $m-1$ copies of the dynamical system $f:[0,1]\rightarrow[0,1]$, $f(x)=x^2$ (from the previous subsection) and attach them to each other.

\begin{figure}[h]
			\centering
			\begin{tikzpicture}
  \begin{axis}[
    axis lines = middle,       
    xlabel = {$x$},
    ylabel = {$y$},
    xmin = -0.2, xmax = 6.8,       
    ymin = -0.5, ymax = 7,  
    grid = major ,              
  ]
  
  \addplot [
    domain=0:1,           
    samples=100,               
    color=blue,
    thick
  ] {x^2};
  \addplot [
    domain=1:2,           
    samples=100,               
    color=blue,
    thick
  ] {1 + (x-1)^2};
  \addplot [
    domain=2:3,           
    samples=100,               
    color=blue,
    thick
  ] {2 + (x-2)^2};
  \addplot [
    domain=3:4,           
    samples=100,               
    color=blue,
    thick
  ] {3 + (x-3)^2};
  \addplot [
    domain=4:5,           
    samples=100,               
    color=blue,
    thick
  ] {4 + (x-4)^2};
  \addplot [
    domain=5:6,           
    samples=100,               
    color=blue,
    thick
  ] {5 + (x-5)^2};
  
  \end{axis}
\end{tikzpicture}
			\caption{Graph of the function $f$ in the case $m=7$}
		\label{grafik}	
\end{figure}
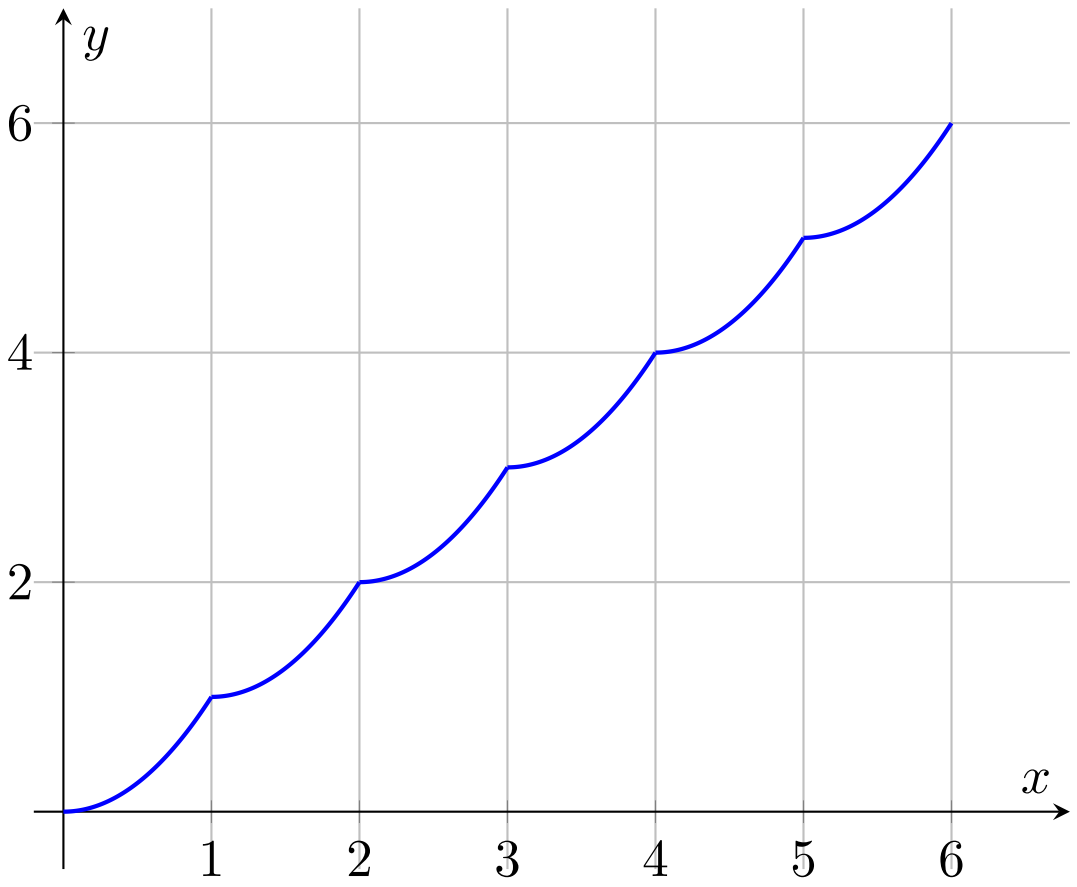

More precisely, we take $X=[0,m-1]$ and define $f:[0,m-1]\rightarrow[0,m-1]$ by 
\begin{equation}\label{dinamički sistem}
  f(x)=k+(x-k)^2\, \mbox{ for } \, x\in[k,k+1], \quad 0\le k\le m-2.  
\end{equation}
(Figure \ref{grafik} presents the graph of this function in the case $m=7$.)

It is readily seen that $f$ is a well defined homeomorphism; that $f\big([k,k+1]\big)=[k,k+1]$ for all $k\in\{0,1,\ldots,m-2\}$; that $f$ is a strictly increasing function; and that fixed points of $f$ are precisely integers from its domain, that is $0,1,\ldots,m-1$.

\medskip

Let us now restate Theorem \ref{m - intro} with a few additional details. 

\begin{theorem}\label{m}
    If $f:[0,m-1]\rightarrow[0,m-1]$ is the dynamical system given by \eqref{dinamički sistem}, then $\mathcal C(f)=\{0,1,\ldots,m-1\}$, and this dynamical system has exactly $m$ chain components, which are $\{0\},\{1\},\ldots,\{m-1\}$.
    
    The induced dynamical system $\widetilde f:\mathcal K([0,m-1])\rightarrow \mathcal K([0,m-1])$ has exactly $m+\binom{m}{2}$ chain components, whose representatives are subsets of $\{0,1,\ldots,m-1\}$ of cardinality $1$ and $2$. The component of $A\in\mathcal C(\widetilde f)$ is the one whose representative is $\{\min A,\max A\}$ (see Lemma \ref{min,max,0,m-1}).
\end{theorem}

Obviously, this theorem generalizes Theorem \ref{m=2}. The rest of this subsection is devoted to proving Theorem \ref{m}.
We follow the steps from the previous subsection. The next proposition generalizes Proposition \ref{0 i 1} and proves the first part of Theorem \ref{m}.

\begin{proposition}\label{0,...,m-1}
    In the dynamical system \eqref{dinamički sistem} one has $\mathcal C(f)=\{0,1\ldots,m-1\}$. Moreover, no two of these points belong to the same chain component, so the chain components are $\{0\},\{1\},\ldots,\{m-1\}$.
\end{proposition}
\begin{proof}
    The proof is essentially the same as the proof of Proposition \ref{0 i 1}.
    The points $0,1,\ldots,m-1$ are chain recurrent because they are fixed by $f$. On the other hand, if $x\in[0,m-1]$ is not an integer, then $f(x)<x$, and one can show by induction on $r$ (as in the proof of Proposition \ref{0 i 1}) that for any $\varepsilon$-chain $(x,x_1,\ldots,x_r)$, where $\varepsilon=(x-f(x))/2$, one has $x_r<x$. Consequently, $x\notin\mathcal C(f)$.

    To complete the proof of the proposition it suffices to show that for any two integers $k$ and $n$ such that $0\le k<n\le m-1$ there is no $(1/8)$-chain from $k$ to $n$. As in the proof of Proposition \ref{0 i 1}, we show that if $(k,x_1,\ldots,x_r)$ is a $(1/8)$-chain, then $x_r<k+1/2$. This is true for $x_0:=k$, and for $1\le i\le r$, if $x_{i-1}<k+1/2$, then $f(x_{i-1})<f(k+1/2)=k+1/4$. From $d(f(x_{i-1}),x_i)<1/8$ we conclude $x_i<k+1/4+1/8<k+1/2$.
\end{proof}

The total number of one-element and two-element subsets of $\{0,1\ldots,m-1\}$ is $m+\binom{m}{2}$. By Proposition \ref{dovoljan uslov} all these subsets are chain recurrent points in the hyperspace $\mathcal K([0,m-1])$, and according to the proof of Theorem \ref{glavna teorema} they all belong to different chain components of $\mathcal K([0,m-1])$. Now it will suffice to verify that any $A\in\mathcal C(\widetilde f)$ is in one of these $m+\binom{m}{2}$ components. 

It is straightforward to generalize Lemma \ref{min,max,0,1}. Namely, the inequalities \eqref{minmax} hold in this dynamical system as well (for the same reasons). Moreover, all discussion prior to Lemma \ref{min,max,0,1} remains valid in this generalized case, and so Proposition \ref{0,...,m-1} implies the following generalization of Lemma \ref{min,max,0,1}.

\begin{lemma}\label{min,max,0,m-1}
    If $A$ is a chain recurrent point in the hyperspace $\mathcal K([0,m-1])$, then $\min A,\max A\in\{0,1,\ldots,m-1\}$.
\end{lemma}

As in the case $m=2$ our aim is to verify that a chain recurrent point $A\in\mathcal K([0,m-1])$ is in the same chain component as $\{\min A,\max A\}$ (note that Propositions \ref{0,...,m-1} and \ref{dovoljan uslov} imply that all subsets of $\{0,1,\ldots,m-1\}$ belong to $C(\widetilde f)$). The proof will be divided into two steps. Let us first show that this holds if $A$ itself is a subset of $\{0,1,\ldots,m-1\}$.

\begin{proposition}\label{prvi deo}
    For a nonempty set $A\subseteq\{0,1,\ldots,m-1\}$ (seen as a chain recurrent point in the hyperspace $\mathcal K([0,m-1])$) one has $A\sim\{\min A,\max A\}$.
\end{proposition}
\begin{proof}
    The proof is by induction on the cardinality of $A$. If $|A|\le2$, then $A=\{\min A,\max A\}$, so there is nothing to prove. This constitutes the base of induction.

    Assume now that $|A|\ge3$ and that the claim is true for all subsets of $\{0,1,\ldots,m-1\}$ with $|A|-1$ elements. Let $A=\{a_1,\ldots,a_{s-2},a_{s-1},a_s\}$, where $a_1<\cdots<a_{s-2}<a_{s-1}<a_s$ (so $a_1=\min A$ and $a_s=\max A$). We are going to prove that $A$ is in the same component as $A'=\{a_1,\ldots,a_{s-2},a_s\}$. By the induction hypothesis, $A'\sim\{a_1,a_s\}$, and this will complete the induction step.

    Let $\varepsilon>0$. Choose $x\in[0,1]$ with the property $1-\varepsilon<x<1$. The sequence $f^n(x)=x^{2^n}$ tends to $0$ (because $x\in[0,1)$), and so there exists a positive integer $r$ such that $0\le f^r(x)<\varepsilon$. Then if we define $x_k=k+x$, $0\le k\le m-2$, we have $k+1-\varepsilon<x_k<k+1$ and $k\le f^r(x_k)=k+x^{2^r}<k+\varepsilon$ for all $k$.

    In order to construct an $\varepsilon$-chain from $A$ to $A'$ it suffices to construct such a chain from $A'\cup\{k+1\}=\{a_1,\ldots,a_{s-2},k+1,a_s\}$ to $A'\cup\{k\}=\{a_1,\ldots,a_{s-2},k,a_s\}$ for every $k\in\{a_{s-2},a_{s-2}+1,\ldots,a_{s-1}-1\}$. Fix such a $k$ and observe the chain
    \begin{equation}\label{lanac1}
        \Big(A'\cup\{k+1\},A'\cup\{x_k\},A'\cup\{f(x_k)\},\ldots,A'\cup\{f^{r-1}(x_k)\},A'\cup\{k\}\Big).
    \end{equation}
    The points $k$, $k+1$ and all points from $A'$ are fixed by $f$. Therefore, $f\big(A'\cup\{f^n(x_k)\}\big)=A'\cup\{f^{n+1}(x_k)\}$ for all $n\ge0$, and in order to verify that \eqref{lanac1} is an $\varepsilon$-chain, we just need to show that $H\big(A'\cup\{k+1\},A'\cup\{x_k\}\big)<\varepsilon$ and $H\big(A'\cup\{f^r(x_k)\},A'\cup\{k\}\big)<\varepsilon$. However, the first distance is at most $d(k+1,x_k)<\varepsilon$ and the second one is at most $d(f^r(x_k),k)<\varepsilon$.

    Similarly, we construct an $\varepsilon$-chain from $A'$ to $A$ by concatenating the chains \eqref{lanac1} for $k\in\{a_{s-1},a_{s-1}+1,\ldots,a_s-1\}$ (in the reverse order---we first take the chain for $k=a_s-1$, then the one for $k=a_s-2$, and so on).
\end{proof}

The second step in proving $A\sim\{\min A,\max A\}$ for an arbitrary $A\in\mathcal C(\widetilde f)$ is to establish that for $\varepsilon>0$ there exist:
\begin{itemize}
    \item[(c1)] an $\varepsilon$-chain from $A$ to $A^{\rightarrow}$, where $A^{\rightarrow}\subseteq\{0,1,\ldots,m-1\}$ is such that $\min(A^{\rightarrow})=\min A$ and $\max(A^{\rightarrow})=\max A$;\\
    \item[(c2)] an $\varepsilon$-chain from $A^{\leftarrow}$ to $A$, where $A^{\leftarrow}\subseteq\{0,1,\ldots,m-1\}$ is such that $\min(A^{\leftarrow})=\min A$ and $\max(A^{\leftarrow})=\max A$.
\end{itemize}
Using Proposition \ref{prvi deo}, we can concatenate the chain (c1) with an $\varepsilon$-chain from $A^{\rightarrow}$ to $\{\min A,\max A\}$ (to obtain an $\varepsilon$-chain from $A$ to $\{\min A,\max A\}$), and an $\varepsilon$-chain from $\{\min A,\max A\}$ to $A^{\leftarrow}$ with the chain (c2) (to obtain an $\varepsilon$-chain from $\{\min A,\max A\}$ to $A$).

In order to construct chains (c1) and (c2), we first define the sets $A^{\rightarrow}$ and $A^{\leftarrow}$:
\[A^{\rightarrow}:=\big\{k\in\{0,1,\ldots,m-1\}\mid A\cap[k,k+1)\neq\emptyset\big\},\]
\[A^{\leftarrow}:=\big\{k\in\{0,1,\ldots,m-1\}\mid A\cap(k-1,k]\neq\emptyset\big\}.\]
It is obvious that $\min(A^{\rightarrow})=\min(A^{\leftarrow})=\min A$ and $\max(A^{\rightarrow})=\max(A^{\leftarrow})=\max A$.

In the following lemma, for a given $\varepsilon>0$, we make some crucial choices.

\begin{lemma}\label{izbori}
 Let $A\in\mathcal C(\widetilde f)$ and $\varepsilon>0$. Then there exist points $x_k\in(k,k+1)$, $0\le k\le m-2$, and a positive integer $r$, such that the following properties hold for all $k\in\{0,1,\ldots,m-2\}$:
 \begin{itemize}
     \item[(1)] $k+1-\varepsilon<x_k<k+1$;\\
     \item[(2)] $k<f^r(x_k)<k+\varepsilon$;\\
     \item[(3)] if $k\in A^{\rightarrow}$, then $A\cap[k,x_k]\neq\emptyset$;\\
     \item[(4)] if $k+1\in A^{\leftarrow}$, then $A\cap[f^r(x_k),k+1]\neq\emptyset$;\\
     \item[(5)] if $k+1\notin A$, then $A\cap[x_k,k+1]=\emptyset$;\\
     \item[(6)] if $k\notin A$, then $A\cap[k,f^r(x_k)]=\emptyset$.
 \end{itemize}
\end{lemma}
\begin{proof}
    For $k\in\{0,1,\ldots,m-2\}$, if $k\in A^{\rightarrow}$, choose $z_k\in A\cap[k,k+1)$, and if $k+1\notin A$, then choose $\delta_{k+1}>0$ such that $(k+1-\delta_{k+1},k+1+\delta_{k+1})\cap A=\emptyset$ (there exists such a $\delta_{k+1}>0$ since $A$ is closed and $k+1\notin A$).

    Let $M\in[0,1)$ be the maximum of the set
    \[\big\{0,1-\varepsilon\big\}\cup\big\{z_k-k\mid k\in A^{\rightarrow}\big\}\cup\big\{1-\delta_{k+1}\mid k\in\{0,1,\ldots,m-2\}, k+1\notin A\big\},\]
    and let $x\in(M,1)$ be arbitrary. Then the numbers
    \begin{equation}\label{x_k}
        x_k:=k+x, \quad 0\le k\le m-2,
    \end{equation}
    satisfy properties (1), (3) and (5).
    Namely, property (1) is satisfied since $1-\varepsilon<x<1$.
    Property (3) is satisfied because for a fixed $k\in A^{\rightarrow}$ we have $x>z_k-k$, which implies $x_k>z_k$, i.e., $z_k\in A\cap[k,x_k]$, and therefore $A\cap[k,x_k]\neq\emptyset$. Finally, property (5) is satisfied since the choice of $x$ ensures that for every $k\in\{0,1,\ldots,m-2\}$ such that $k+1\notin A$ we have $x>1-\delta_{k+1}$ i.e., $x_k\in(k+1-\delta_{k+1},k+1)$, which in turn implies $A\cap[x_k,k+1]=\emptyset$.
\medskip

    Now we choose $r$ so that the properties (2), (4) and (6) hold. We know that the decreasing sequence $x^{2^n}$ tends to zero, so there is a positive integer $n_0$ such that $x^{2^r}<\varepsilon$ for all $r\ge n_0$. Therefore, $f^r(x_k)=k+x^{2^r}<k+\varepsilon$ for all $k$ and all $r\ge n_0$. So in order for (2) to hold it suffices to take any $r\ge n_0$. If $k+1\in A^{\leftarrow}$, then we can fix $y_k\in(k,k+1]\cap A$, and (in order to achieve (4)) choose a positive integer $r_k$ such that $f^{r_k}(x_k)\le y_k$ (which exists because $f^n(x_k)$ tends to $k$). Finally, if $k\notin A$, then take $\delta_k>0$ such that $(k-\delta_k,k+\delta_k)\cap A=\emptyset$, and a positive integer $\widetilde r_k$ that satisfies $f^{\widetilde r_k}(x_k)<k+\delta_k$. Therefore, to ensure properties (2), (4) and (6) it is sufficient to define $r$ as the maximum of the set
    \[\big\{n_0\big\}\cup\big\{r_k\mid k\in\{0,1,\ldots,m-2\}, k+1\in A^{\leftarrow}\big\}\cup\big\{\widetilde r_k\mid k\in\{0,1,\ldots,m-2\}\setminus A\big\}.\]
    This completes the proof.
\end{proof}

We are now ready to construct chains (c1) and (c2). These chains will be a generalization of the corresponding chains constructed in the previous subsection (in that construction $m=2$, $\min A=0$, $\max A=1$, and so $A^{\rightarrow}=A^{\leftarrow}=\{0,1\}$).

\begin{proposition}\label{drugi deo}
    For $A\in\mathcal C(\widetilde f)$ and an arbitrary $\varepsilon>0$ there exist $\varepsilon$-chains 
    \[\big(A,A_0,A_1,\ldots,A_{r-1},A^{\rightarrow}\big)\, \mbox{ and } \, \big(A^{\leftarrow},B_0,B_1,\ldots,B_{r-1},A\big)\]
    in the hyperspace $\mathcal K([0,m-1])$.
\end{proposition}
\begin{proof}
By Lemma \ref{izbori}, there exist points $x_k\in(k,k+1)$, $0\le k\le m-2$, and a positive integer $r$ that satisfy properties (1)--(6) from the lemma.

\medskip 

In order to obtain the first chain we define
\[A_n=\Big(\bigcup_{k=0}^{m-2}[k,f^n(x_k)]\cap f^{n+1}(A)\Big)\cup\{\max A\},\quad n\ge0.\]
It is straightforward that $f(A_n)=A_{n+1}$. It remains to show that
\begin{equation}\label{nejednakosti3}
H(f(A),A_0)<\varepsilon \quad \mbox{ and } \quad H(A_r,A^{\rightarrow})<\varepsilon.
\end{equation}

We have $A_0=\big(\bigcup_{k=0}^{m-2}[k,x_k]\cap f(A)\big)\cup\{\max A\}\subseteq f(A)$. On the other hand, if $y\in f(A)\setminus A_0$, then $k_0+1-\varepsilon<x_{k_0}<y<k_0+1$ for some $k_0\in\{0,1,\ldots,m-2\}$. But $y=f(a)$ for some $a\in A$, so we have $x_{k_0}<y<a<k_0+1$. Property (5) from Lemma \ref{izbori} implies $k_0+1\in A$, and since $k_0+1$ is an integer (hence a fixed point of $f$), we actually have $k_0+1\in A_0$. So $d(y,A_0)\le d(y,k_0+1)<\varepsilon$. This proves the first inequality in \eqref{nejednakosti3}.

In order to prove the second inequality, we proceed as follows. Let $k\in A^{\rightarrow}$. Then either $k=\max A$ or $k<m-1$ and there exists $\widetilde a\in[k,x_k]\cap A$ (by property (3) from Lemma \ref{izbori}). In the former case $k\in A_r$, and consequently $d(k,A_r)=0$. In the latter case, $f^{r+1}(\widetilde a)\in[k,f^{r+1}(x_k)]\cap f^{r+1}(A)\subseteq[k,f^r(x_k)]\cap f^{r+1}(A)$. So $f^{r+1}(\widetilde a)\in A_r$ and 
\[d(k,A_r)\le d(k,f^{r+1}(\widetilde a))\le d(k,f^r(x_k))=f^r(x_k)-k<\varepsilon\]
(by property (2) from Lemma \ref{izbori}).

Now take $z\in A_r=\big(\bigcup_{k=0}^{m-2}[k,f^r(x_k)]\cap f^{r+1}(A)\big)\cup\{\max A\}$, and let us prove that $d(z,A^{\rightarrow})<\varepsilon$. If $z=\max A$, then $z\in A^{\rightarrow}$, and so $d(z,A^{\rightarrow})=0$. If $z\in[k_0,f^r(x_{k_0})]\cap f^{r+1}(A)$ for some $k_0$, then $f^{-r-1}(z)\in[k_0,f^{-1}(x_{k_0})]\cap A\subseteq[k_0,k_0+1)\cap A$.
From the definition of the set $A^{\rightarrow}$, we conclude $k_0\in A^{\rightarrow}$, which means that $d(z,A^{\rightarrow})\le d(z,k_0)\le d(f^r(x_{k_0}),k_0)<\varepsilon$. We conclude that $H(A_r,A^{\rightarrow})<\varepsilon$.

\medskip

We now move on to constructing the second chain. Define
\[B_n=\{\min A\}\cup\Big(\bigcup_{k=0}^{m-2}[f^n(x_k),k+1]\cap f^{n-r}(A)\Big),\quad n\ge0.\]
Again, $f(B_n)=B_{n+1}$. Since $f(A^{\leftarrow})=A^{\leftarrow}$ we need to establish the 
inequalities 
\begin{equation}\label{nejednakosti4}
H(A^{\leftarrow},B_0)<\varepsilon \quad \mbox{ and } \quad H(B_r,A)<\varepsilon.
\end{equation}

For the first one, take $k+1\in A^{\leftarrow}$. If $k+1=\min A$, then $k+1\in B_0$, and so $d(k+1,B_0)=0$. If not, then $0\le k\le m-2$, and by property (4) from Lemma \ref{izbori} there exists $\widetilde a\in [f^r(x_k),k+1]\cap A$. But then $f^{-r}(\widetilde a)\in [x_k,k+1]\cap f^{-r}(A)\subseteq B_0$, and therefore, $d(k+1,B_0)\le d(k+1,f^{-r}(\widetilde a))\le k+1-x_k<\varepsilon$ (by property (1) from Lemma \ref{izbori}).

Now take $b\in B_0=\{\min A\}\cup\big(\bigcup_{k=0}^{m-2}[x_k,k+1]\cap f^{-r}(A)\big)$ and let us prove that $d(b,A^{\leftarrow})<\varepsilon$. In the case $b=\min A$ there is nothing to prove, since $\min A\in A^{\leftarrow}$. So the interesting case is $b\in[x_{k_0},k_0+1]\cap f^{-r}(A)$ for some $k_0\in\{0,1,\ldots,m-2\}$. In that case $f^r(b)\in[f^r(x_{k_0}),k_0+1]\cap A\subseteq(k_0,k_0+1]\cap A$, which means that $k_0+1\in A^{\leftarrow}$. Therefore, $d(b,A^{\leftarrow})\le d(b,k_0+1)\le k_0+1-x_{k_0}<\varepsilon$. We conclude that $H(A^{\leftarrow},B_0)<\varepsilon$.

To prove the second inequality in \eqref{nejednakosti4}, we first note that $B_r=\{\min A\}\cup\big(\bigcup_{k=0}^{m-2}[f^r(x_k),k+1]\cap A\big)\subseteq A$. So to complete the proof of the proposition we are left to establish that for $a\in A\setminus B_r$ one has $d(a,B_r)<\varepsilon$. From $a\notin B_r$ we conclude that $k_0<a<f^r(x_{k_0})$ for some $k_0\in\{0,1,\ldots,m-2\}$. Property (6) from Lemma \ref{izbori} implies $k_0\in A$, and consequently, $k_0\in B_r$. Therefore, $d(a,B_r)\le d(a,k_0)<f^r(x_{k_0})-k_0<\varepsilon$ (by property (2) from Lemma \ref{izbori}).
\end{proof}

As we have already pointed out, Propositions \ref{prvi deo} and \ref{drugi deo} complete the proof of Theorem \ref{m}.

\subsection{There is no upper bound}

The aim of this subsection is to prove that for all positive integers $m$ and $N$, there is a dynamical system $f:X\rightarrow X$ with $m$ chain components such that the induced system $\widetilde f:\mathcal K(X)\rightarrow \mathcal K(X)$ has at least $N$ chain components. In other words, if we have a dynamical system with $m$ chain components, then the number of chain components in the induced system may be arbitrarily large (there is no upper bound for this number in terms of $m$).

\medskip

For convenience let us first consider the case $m=1$ (and arbitrary $N$). Let $X=\{x_1,x_2,\ldots,x_N\}$ be a discrete metric space with $N$ points ($d(x_i,x_j)=1$ if $1\le i<j\le N$), and let $f:X\rightarrow X$ be the cyclic permutation given with: 
\[f(x_i)=x_{i+1},\, 1\le i\le N-1, \quad f(x_N)=x_1.\]
All points in $X$ are $N$-periodic, and hence chain recurrent. Furthermore, any two of them are in the same chain component (since $(x_1,x_2,\ldots,x_N,x_1)$ is an $\varepsilon$-chain for any $\varepsilon>0$). So $X=\mathcal C(f)$, and this is the only chain component in this dynamical system. (Note that Proposition \ref{dovoljan uslov} implies that $\mathcal C(\widetilde f)=\mathcal K(X)=\mathcal P(X)\setminus\{\emptyset\}$.)

However, if we take a $(1/2)$-chain $(A_0,A_1,\ldots,A_r)$ in the induced system $\mathcal K(X)$, then it must be $f(A_j)=A_{j+1}$, $0\le j\le r-1$ (because the distance between two distinct nonempty subsets of $X$ is equal to $1$). In particular, all sets in a $(1/2)$-chain must have the same cardinality. Therefore, the $N$ subsets $X_k=\{x_1,x_2,\ldots,x_k\}$, $1\le k\le N$, all belong to different chain components in $\mathcal K(X)$.

\medskip

In the case of arbitrary $m\ge1$ we can add to the previous dynamical system $m-1$ points $y_1,y_2,\ldots,y_{m-1}$, and extend $f$ in such a way that these points are fixed. So now we have $X=\{x_1,x_2,\ldots,x_N,y_1,y_2,\ldots,y_{m-1}\}$ (with the discrete metric), and $f:X\rightarrow X$ is defined by: 
\[f(x_i)=x_{i+1},\, 1\le i\le N-1, \quad f(x_N)=x_1,\quad f(y_j)=y_j, \, 1\le j\le m-1.\]
As in the case $m=1$, $\mathcal C(f)=X$ and the set $\{x_1,x_2,\ldots,x_N\}$ is a chain component. The other chain components are $\{y_1\},\{y_2\},\ldots,\{y_{m-1}\}$ (since there is no $(1/2)$-chain from $y_j$ to any other point in $X$). 

Again, $\mathcal C(\widetilde f)=\mathcal K(X)=\mathcal P(X)\setminus\{\emptyset\}$, and for the same reason as above, the points (nonempty subsets of $X$) in the same chain component of the induced dynamical system must have the same cardinality. Therefore, the hyperspace $\mathcal K(X)$ has at least $N+m-1$ chain components.

\section*{Acknowledgements}
The author is grateful to Jelena Kati\' c and Darko Milinkovi\' c for their ongoing guidance, encouragement and support. 

\bibliographystyle{amsplain}

\end{document}